\documentclass[11pt,a4paper]{amsart}
\usepackage[T1]{fontenc}
\usepackage[utf8]{inputenc}
\usepackage{lmodern}
\usepackage{amsmath,amssymb,amsthm,amscd,mathtools}
\usepackage[hmargin=28mm,vmargin=27mm]{geometry}
\usepackage[expansion=false]{microtype}
\usepackage[hidelinks,pdfencoding=auto,psdextra]{hyperref}
\hypersetup{pdftitle={The section conjecture for projective Fermat curves over the rational numbers},
            pdfauthor={Zhong-Peng Zhou}}
\usepackage[nameinlink,capitalise,noabbrev]{cleveref}

\newtheorem*{conjecture}{Conjecture}
\newtheorem{theorem}{Theorem}[section]
\newtheorem{corollary}[theorem]{Corollary}
\newtheorem{proposition}[theorem]{Proposition}
\newtheorem{lemma}[theorem]{Lemma}
\theoremstyle{remark}
\newtheorem{remark}[theorem]{Remark}
\crefname{section}{Section}{Sections}
\Crefname{section}{Section}{Sections}
\crefname{theorem}{Theorem}{Theorems}
\Crefname{theorem}{Theorem}{Theorems}
\crefname{proposition}{Proposition}{Propositions}
\Crefname{proposition}{Proposition}{Propositions}
\crefname{lemma}{Lemma}{Lemmas}
\Crefname{lemma}{Lemma}{Lemmas}
\crefname{remark}{Remark}{Remarks}
\Crefname{remark}{Remark}{Remarks}
\crefname{corollary}{Corollary}{Corollaries}
\Crefname{corollary}{Corollary}{Corollaries}
\numberwithin{equation}{section}

\newcommand{\Q}{\mathbb{Q}}
\newcommand{\Z}{\mathbb{Z}}
\newcommand{\F}{\mathbb{F}}
\newcommand{\A}{\mathbb{A}}
\newcommand{\fab}{\mathrm{f\text{-}ab}}
\newcommand{\chil}{\overline{\chi}_{\ell}}
\DeclareMathOperator{\Gal}{Gal}
\DeclareMathOperator{\GL}{GL}
\DeclareMathOperator{\PGL}{PGL}
\DeclareMathOperator{\Sec}{Sec}
\DeclareMathOperator{\Br}{Br}
\DeclareMathOperator{\im}{im}
\DeclareMathOperator{\Isom}{Isom}

\title[The section conjecture for Fermat curves]{The section conjecture for projective Fermat curves\\ over the rational numbers}
\author{Zhong-Peng Zhou}
\email{zhouzhongpeng@westlake.edu.cn}
\date{}

\begin{document}

\begin{abstract}
We prove Grothendieck's section conjecture over $\mathbb Q$ for the
projective Fermat curves $X^n+Y^n=Z^n$ of every degree $n\geq4$.
The local section theorems of OpenAI and Mochizuki reduce the
problem to recovering a rational point from the local points
attached to a section. In prime degree $\ell\geq5$, the projective
action on the $\ell$-torsion of the Legendre family extends across
the coordinate axes. We lift its composite with a section to a
linear Galois representation and use modularity to show that it
preserves a line. This gives a finite \'etale cover to which the
section lifts and which maps nonconstantly to $X_0(4\ell)$. Stoll's results on finite descent then identify the
section. Power maps reduce the remaining cases to prime
degree or to the elliptic curves $X_0(27)$ and $X_0(32)$.
\end{abstract}
\maketitle

\section{Introduction}

The Fermat curve $F_n$ of degree $n$ is the smooth projective
plane curve over $\Q$ defined by
\[
                         X^n+Y^n=Z^n.
\]
By Fermat's Last Theorem, every rational point of $F_n$ lies on
a coordinate axis when $n\geq3$. Each of these points determines
a section of the exact sequence of \'etale fundamental groups of
$F_n$ over $\Q$.

For a smooth projective geometrically connected curve $C$ over a
number field $k$, write $G_k=\Gal(\bar k/k)$. A choice of
geometric base point gives the exact sequence
\begin{equation}\label{eq:fundamental-sequence}
 1\longrightarrow \Delta_C:=\pi_1(C_{\bar k})
 \longrightarrow \Pi_C:=\pi_1(C)
 \xrightarrow{q_C}G_k\longrightarrow 1.
\end{equation}
We write $\Sec(C/k)$ for the set of continuous sections of $q_C$
up to conjugation by $\Delta_C$. A point $x\in C(k)$ gives a
section $s_x$ by functoriality. Changing the path to the base
point conjugates $s_x$ by an element of $\Delta_C$, so we have a
well-defined map
\[
       \kappa_C:C(k)\longrightarrow\Sec(C/k),\qquad x\longmapsto[s_x].
\]
A section $s$ is \emph{geometric} if $[s]$ lies in this image.

\begin{conjecture}[Grothendieck's section conjecture]
For every smooth projective geometrically connected curve $C$ of
genus at least two over a number field $k$, the map $\kappa_C$ is
bijective.
\end{conjecture}

Since $F_n$ has genus $(n-1)(n-2)/2$, the conjecture applies to
$F_n$ precisely when $n\geq4$.

\begin{theorem}\label{thm:main}
For every integer $n\geq4$, Grothendieck's section conjecture
holds for the projective Fermat curve $F_n$ over $\Q$.
\end{theorem}

For $n\geq4$, this gives three section classes in odd degree and
four in even degree. They correspond to the points
\[
\begin{cases}
 [0:1:1],\ [1:0:1],\ [1:-1:0] & \text{if $n$ is odd},\\
 [0:1:1],\ [0:-1:1],\ [1:0:1],\ [-1:0:1] & \text{if $n$ is even}.
\end{cases}
\]

To pass from prime to composite degrees, we use the morphisms
$F_n\to F_d$ given by raising each coordinate to the power $n/d$,
where $d\geq3$ divides $n$. The same argument gives the following
corollary.

\begin{corollary}\label[corollary]{cor:dominant}
Grothendieck's section conjecture holds for every smooth
projective geometrically connected curve $C/\Q$ admitting a
nonconstant $\Q$-morphism $C\to F_n$ for some $n\geq4$.
\end{corollary}

\subsection*{The proof in prime degree}
Fix a prime $\ell\geq5$ and a section $s$ of $F_\ell/\Q$.
At each prime $p$, the $p$-adic section theorem of OpenAI
\cite[Theorem~1.1]{OpenAI} gives a unique $x_p\in F_\ell(\Q_p)$
inducing the restriction of $s$ to $G_{\Q_p}$. At the real place
Mochizuki's theorem \cite[Corollary~3.13]{Mochizuki} gives a
connected component of $F_\ell(\mathbb R)$, any point of which
induces the real restriction of $s$. The problem is to recover
a single rational point from these local data.

Write $U_\ell\subset F_\ell$ for the open curve where $XYZ\ne0$.
We call the points of $F_\ell\setminus U_\ell$ the boundary points.
Steklov \cite[Theorem~5.14]{Steklov} proved that every Selmer
section of $U_\ell/\Q$ is cuspidal for $\ell\geq7$. Here the
Selmer condition on an open curve allows both local point sections
and sections in the decomposition group of a local cusp. A
cuspidal section maps to the section of a rational boundary point
on $F_\ell$. To use this result for $s$ one would first have to
lift $s$ to a Selmer section of $U_\ell$.

Steklov's use of the Frey curve and modularity suggests a way
to work directly with $s$. Consider the Legendre family over $U_\ell$
\[
 E_t:\quad \eta^2=\xi(\xi-1)(\xi-t),\qquad t=-(Y/X)^\ell.
\]
Denote the monodromy representation on $E_t[\ell]$ by $r_\ell$.
At a point with $X=0$, a generator of geometric inertia acts by
$-I$. At the other boundary points it acts by $I$. Thus the
action on the \emph{lines} in $E_t[\ell]$ extends over the boundary.
Writing $R_\ell$ for the extended representation, we obtain the
commutative diagram
\[
\begin{CD}
 @. \Pi_{U_\ell} @>{r_\ell}>> \GL_2(\F_\ell)\\
 @. @VVV @VVV\\
 G_\Q @>{s}>> \Pi_{F_\ell} @>{R_\ell}>> \PGL_2(\F_\ell)
\end{CD}
\]
The bottom row defines $R_\ell\circ s$ on $G_\Q$ without lifting
$s$ to $U_\ell$.

The representation $R_\ell\circ s$ admits a linear lift with
cyclotomic determinant (\cref{sec:lifting}). Even when $x_p$ is
a boundary point, evaluation at a nearby point of $U_\ell(\Q_p)$
gives the same projective representation locally. Thus the
ramification of the lift can be computed from local Frey curves.
If the lift were irreducible, a suitable quadratic twist would
have Serre weight two and conductor two. Modularity rules this out
because $S_2(\Gamma_0(2))=0$ (\cref{sec:local}).

The resulting invariant line determines a finite \'etale cover
$Y\to F_\ell$ to which $s$ lifts. In \cref{sec:fixed} we use
the line and the rational $2$-torsion of the Legendre family to
construct a nonconstant map $Y\to X_0(4\ell)$. Stoll's results
on finite descent then give a rational point inducing $s$.

The construction at level $4\ell$ also appears in
\cite[\S1.3 and proof of Theorem~4.3(i)]{SteklovGL}.
The preprint \cite[\S\S5--8]{AffineNote} treats the affine problem
in all degrees $n\geq3$ and uses the same modular curves in low
degree. The maps from the projective curves of degrees three
and four are given in \cref{sec:completion}.

\subsection*{Use of AI}
The author used generative AI to help develop and check the proofs,
locate references, and draft and revise the manuscript.

\section{Sections and finite descent}\label{sec:descent}

Throughout this section $C$ is a smooth projective geometrically
connected curve over a number field $k$. For each place $v$ we
choose compatible algebraic closures. The geometric fundamental
group is invariant under extension of algebraically closed fields
\cite[Tag 0A49]{Stacks}. Thus pulling back \eqref{eq:fundamental-sequence}
along $G_{k_v}\to G_k$ gives the exact sequence for $C_{k_v}$.
For a section $s$ of $q_C$, we denote its restriction to $G_{k_v}$ by $s_v$.

A section $s$ is called a \emph{Selmer section} if for every $v$
there is an $x_v\in C(k_v)$ with $[s_v]=[s_{x_v}]$. The local
section theorems cited in the introduction show that every section
is Selmer when $C$ has genus at least two. We keep the distinction
here because some of the curves to which we map have genus one.

If a nonconstant morphism $f:C\to T$ to a curve of positive genus
sends a Selmer section to the section of $P\in T(k)$, its local
points at the finite places lie above $P$. Descent will show that
they come from a single point of this finite fibre.

\subsection{Lifting local points}
Fix a representative $s:G_k\to\Pi_C$. A \emph{finite \'etale
neighbourhood} of $s$ is a connected finite \'etale cover
$h:Y\to C$ with a choice of geometric point over the base point
such that the corresponding open subgroup $H\subset\Pi_C$
contains $s(G_k)$. We denote by $s_Y$ the section obtained by
regarding $s$ as a map into $H=\Pi_Y$.

The geometric fibre of $h$ at the base point is the set of left
cosets $\Pi_C/H$. Since $\Pi_C=\Delta_Cs(G_k)$, the geometric
group $\Delta_C$ acts transitively on these cosets. In particular,
$Y$ is geometrically connected. A path from the base point to a
point $x\in C(k)$ identifies the geometric fibre at $x$ with
$\Pi_C/H$, on which $g\in G_k$ now acts by $s_x(g)$. Thus a
$k$-point above $x$ amounts to a coset fixed by $s_x(G_k)$.

\begin{lemma}\label[lemma]{lem:local-lift}
Suppose $s$ is Selmer and $x_v\in C(k_v)$ induces $s_v$.
For every finite \'etale neighbourhood $h:Y\to C$ of $s$ there is
a point $y_v\in Y(k_v)$ above $x_v$ inducing $(s_Y)_v$.
In particular, $s_Y$ is Selmer.
\end{lemma}
\begin{proof}
Choose $\delta_v\in\Delta_C$ such that
$s_v=\delta_v s_{x_v}\delta_v^{-1}$. Since $s_v(G_{k_v})\subset H$,
the group $s_{x_v}(G_{k_v})$ fixes the coset $\delta_v^{-1}H$.
Let $y_v$ be the corresponding point of the fibre. Transporting
this coset to $H$ by $\delta_v$ identifies the section of $y_v$
with $\delta_v s_{x_v}\delta_v^{-1}=s_v$ in $H$. The ambiguity in
this transport is conjugation by $\Delta_C\cap H=\Delta_Y$.
\end{proof}

A point on a single neighbourhood need not induce $s$. The next
lemma explains why it suffices to find points on all neighbourhoods
without making compatible choices.

\begin{lemma}[Neighbourhood criterion]\label[lemma]{lem:neighbourhood}
Let $S\subset C(k)$ be finite. Assume that every finite \'etale
neighbourhood of $s$ has a $k$-point lying above some point of $S$.
Then $s$ is induced by a point of $S$.
\end{lemma}

\begin{proof}
The geometric fundamental group $\Delta_C$ is topologically finitely
generated, by comparison with the fundamental group of a compact
Riemann surface. Its characteristic open subgroups $K$ are cofinal.
Indeed, there are only finitely many open subgroups of any given
index, and their intersection is characteristic. In particular
each $K$ is normal in $\Pi_C$. Put $H_K=K s(G_k)$ and let
$Y_K\to C$ correspond to $H_K$.

The nonempty sets $S\cap\im(Y_K(k)\to C(k))$ have the finite
intersection property, since we can replace finitely many $K$ by
their intersection. Since $S$ is finite, we may choose
$x\in S$ belonging to all these images. Fix a representative $s_x$. For each $K$ a rational
point above $x$ gives a fixed coset $\delta H_K$ with
$\delta\in\Delta_C$. Thus $\delta^{-1}s_x(g)\delta$ lies in
$H_K$ and projects to $g$, so it lies in $K s(g)$. It follows that
\[
 D_K=\{\delta\in\Delta_C:\
   \delta^{-1}s_x(g)\delta\equiv s(g)\pmod K
   \text{ for every }g\in G_k\}
\]
is nonempty. These sets are closed in the compact group $\Delta_C$
and again have the finite intersection property. Any element of
their intersection conjugates $s$ to $s_x$ because
$\bigcap_K K$ is trivial.
\end{proof}

\subsection{Local points in a finite subscheme}
We recall the finite support argument of Stix
\cite[\S3, Corollary~5]{StixBirational} in a form that also applies
in genus one. See also \cite[Lemma~3.18 and Proposition~3.19]{Steklov}.
For a proper $k$-variety $V$ write
\[
 V(\A_k)_\bullet=
 \prod_{v\text{ finite}}V(k_v)\ \times\!
 \prod_{v\text{ real}}\pi_0(V(k_v)).
\]
Here $\pi_0$ denotes the set of connected components for the real
analytic topology. We omit complex places following
\cite[\S1]{StollErrata}. Let $V(\A_k)_\bullet^{\fab}$
be the subset surviving finite abelian descent. This means that
for each torsor under a finite commutative $k$-group scheme the
adelic point lifts to some global twist of that torsor.

\begin{lemma}
\label[lemma]{lem:selmer-descent}
Let $s$ be a Selmer section of $C/k$. Any choice
of associated local points gives an element of
$C(\A_k)_\bullet^{\fab}$.
\end{lemma}
\begin{proof}
A torsor $T\to C$ under a finite commutative $k$-group scheme $M$
has class $[T]\in H^1(\Pi_C,M(\bar k))$, since $M$ is \'etale
in characteristic zero. Put $\xi=s^*[T]\in H^1(k,M)$. The
geometric group acts trivially on $M(\bar k)$, so conjugating
$s_v$ by $\Delta_C$ does not affect the pullback. Hence
$[T_{x_v}]=\xi|_{G_{k_v}}$ for every $v$. The twist of class
$[T]-q_C^*\xi$ has a local point above each $x_v$, as required.
\end{proof}

\begin{proposition}\label[proposition]{prop:support}
Let $C/k$ have genus at least one and let $s$ be a Selmer section
with associated local points $x_v$. Suppose there is a finite
closed subscheme $D\subset C$ such that $x_v\in D(k_v)$ at every
finite place $v$. Then $s$ is induced by a point of $D(k)$.
\end{proposition}

\begin{proof}
Let $h:Y\to C$ be any finite \'etale neighbourhood of $s$.
The curve $Y$ has genus at least one by Riemann--Hurwitz.
By \cref{lem:local-lift} we can choose local points $y_v$ of
$s_Y$ above $x_v$. They survive finite abelian descent by
\cref{lem:selmer-descent}. For every finite $v$, the point $y_v$
lies in $h^{-1}(D)$. Stoll's Theorem~8.2 \cite{Stoll} therefore
gives a $k$-point of $Y$ above $D$. Membership at a set of finite
places of density one suffices, with no restriction at the real
places \cite[\S3]{StollErrata}. Apply \cref{lem:neighbourhood}
with $S=D(k)$.
\end{proof}

\subsection{Morphisms to curves of positive genus}
Let $K$ be a number field or a finite extension of $\Q_p$.
For a smooth projective curve $T/K$ of positive genus, the
point-to-section map is injective. Indeed, suppose $P,Q\in T(K)$
give the same section class. Use $P$ to embed $T$ in its
Jacobian $J$. The fibres at $P$ and $Q$ of each multiplication
cover $[m]:J\to J$, pulled back to $T$, have the same class by
the argument of \cref{lem:selmer-descent}. The Kummer sequence
then gives
\[
 [Q-P]\in\bigcap_{m\geq1}mJ(K)=0.
\]
For number fields the equality is a consequence of the
Mordell--Weil theorem. Over a $p$-adic field, $J(K)$ is a compact
totally disconnected group, so its finite quotients separate points.
Thus $Q=P$.

For two curves of genus at least two, Steklov's Lemma~2.8
\cite{SteklovGL} gives the following assertion. The same argument
allows a target of genus one.

\begin{proposition}\label[proposition]{prop:transfer}
Let $f:C\to T$ be a nonconstant morphism of smooth projective
geometrically connected curves over a number field $k$, with
$T$ of positive genus. If $s$ is a Selmer section of $C$ and
$f_*s$ is induced by $P\in T(k)$, then $s$ is induced by a
$k$-point of the fibre $f^{-1}(P)$.
\end{proposition}

\begin{proof}
Choose local points $x_v$ inducing $s_v$. At every finite place,
$f(x_v)$ and $P$ give the same local section class. By the
injectivity just proved, $f(x_v)=P$. The morphism $f$ is finite,
and $C$ has positive genus by Riemann--Hurwitz. Apply
\cref{prop:support} to $D=f^{-1}(P)$.
\end{proof}

\subsection{Modular curves}
Write $X_0(N)$ for the compactified modular curve of elliptic
curves with a cyclic subgroup of order $N$.

\begin{corollary}\label[corollary]{cor:descent-criterion}
Let $C/\Q$ have positive genus and let $s$ be a Selmer section
of $C$. Suppose a finite \'etale neighbourhood $Y\to C$ of $s$
admits a nonconstant morphism over $\Q$ to $X_0(N)$, where
$g(X_0(N))\geq1$. Then $s$ is geometric.
\end{corollary}

\begin{proof}
Write $f:Y\to X_0(N)$ for the morphism. By \cref{lem:local-lift}
the section $s_Y$ is Selmer, hence so is $f_*s_Y$. By
\cref{lem:selmer-descent} and Stoll's Corollary~8.8 \cite{Stoll},
its local points give an element of
$X_0(N)(\A_\Q)_\bullet^{\fab}=X_0(N)(\Q)$. Thus $f_*s_Y$
is geometric by \cref{prop:support} applied to the resulting rational point.
By \cref{prop:transfer}, $s_Y$ is geometric, and so is $s$.
\end{proof}

\begin{remark}\label[remark]{rem:elliptic}
An elliptic curve $E/\Q$ with $L(E,1)\ne0$ can replace $X_0(N)$
by \cite[Theorem~8.6]{Stoll} and \cite[\S\S2--3]{StollErrata}.
For curves of genus at least two mapping directly to $E$, see
also \cite[Corollary~8.3(i)]{OpenAI}.
\end{remark}

\section{The Legendre family on the Fermat curve}\label{sec:lifting}

Fix a prime $\ell\geq5$. Over $U_\ell$ the lines in the
$\ell$-torsion of the Legendre family form a finite \'etale cover.
To apply \cref{cor:descent-criterion} we must extend this cover
across the boundary and find a component to which the given
section lifts. We begin with the extension.

\subsection{Monodromy at the boundary}
On $U_\ell$ the functions $t=-(Y/X)^\ell$ and $1-t=(Z/X)^\ell$
are both invertible. The equation
\begin{equation}\label{eq:legendre-map}
 E:\quad \eta^2=\xi(\xi-1)(\xi-t)
\end{equation}
therefore defines an elliptic scheme over $U_\ell$. Its three
nonzero points of order two have $\xi$-coordinates $0,1,t$,
and its $j$-invariant
\[
                 j(E)=256\,\frac{(1-t+t^2)^3}{t^2(1-t)^2}
\]
is nonconstant. Choose a basis of $E[\ell]$ at a geometric base
point of $U_\ell$. Write $r_\ell:\Pi_{U_\ell}\to\GL_2(\F_\ell)$
for the resulting representation and $\mathbb P r_\ell$ for its
projectivization. We use the notation of \eqref{eq:fundamental-sequence}
also for open curves.

\begin{proposition}\label[proposition]{prop:projective-extension}
For the inclusion $j:U_\ell\hookrightarrow F_\ell$ there is a unique
homomorphism $R_\ell:\Pi_{F_\ell}\to\PGL_2(\F_\ell)$ such that
$\mathbb P r_\ell=R_\ell\circ j_*$.
\end{proposition}

\begin{proof}
The map $t:F_\ell\to\mathbb P^1$ has ramification index $\ell$
at every point above $0$, $1$ and $\infty$. Indeed,
\[
 t=-(Y/X)^\ell,\qquad 1-t=(Z/X)^\ell,\qquad t^{-1}=-(X/Y)^\ell,
\]
and each coordinate line meets $F_\ell$ transversely at points
where the other two coordinates are nonzero.

Over $\mathbb C$, suitable loops around $0,1,\infty$ act on the
first homology of a Legendre fibre by the matrices
\[
 M_0=\begin{pmatrix}1&2\\0&1\end{pmatrix},\qquad
 M_1=\begin{pmatrix}1&0\\-2&1\end{pmatrix},\qquad
 M_\infty=\begin{pmatrix}1&-2\\2&-3\end{pmatrix}
\]
respectively \cite[Lemma~16]{StixBirational}. On a complex elliptic
curve with period lattice $\Lambda$, the identification
$\Lambda/\ell\Lambda\simeq\ell^{-1}\Lambda/\Lambda$ identifies
homology modulo $\ell$ with $\ell$-torsion. Comparison of finite
topological and \'etale covers therefore gives the same geometric
inertia actions on the torsion, up to choice of generators and basis.

A loop at a point of the pullback goes $\ell$ times around the
corresponding puncture. Since
\[
 (M_0-I)^2=(M_1-I)^2=(M_\infty+I)^2=0,
\]
the three actions after pullback are $I,I,-I$ modulo $\ell$.
All three become trivial in $\PGL_2(\F_\ell)$.

The kernel of $j_*$ is the closed normal subgroup of $\Pi_{U_\ell}$
generated by the geometric inertia groups at the boundary points.
Since $\mathbb P r_\ell$ is trivial on each of these groups, we have
\[
    \ker(j_*)\subseteq\ker(\mathbb P r_\ell).
\]
Hence, by the surjectivity of $j_*$, the representation
$\mathbb P r_\ell$ factors uniquely through $\Pi_{F_\ell}$.
\end{proof}

\subsection{Specialization at a boundary point}
Let $s$ be a Selmer section of $F_\ell$. At a place $v$ choose a
point $x_v\in F_\ell(\Q_v)$ inducing $s_v$. If $x_v\in U_\ell(\Q_v)$,
then $(R_\ell\circ s)|_{G_{\Q_v}}$ is conjugate to the projective
action on $E_{x_v}[\ell]$. At a boundary point there is no smooth
elliptic fibre, but the finite \'etale torsor defined by $R_\ell$
still has a fibre. We use the following elementary observation.

\begin{lemma}\label[lemma]{lem:local-constancy}
Let $K$ be a completion of a number field, $C/K$ a smooth
geometrically connected curve and $T\to C$ a torsor under a
finite constant group $H$. The isomorphism class of the $H$-torsor
$T_x$ is locally constant on $C(K)$ in the analytic topology. For
any nonempty open $U\subset C$ and any $x\in C(K)$ there are
$u\in U(K)$ arbitrarily close to $x$ with $T_u\simeq T_x$.
\end{lemma}

\begin{proof}
The finite \'etale scheme $\Isom_H(T_x\times_K C,T)$ over $C$ has
a $K$-point above $x$, given by the identity. By the local inverse
function theorem its image on $K$-points contains a neighbourhood
of $x$. Every fibre in this neighbourhood is isomorphic to $T_x$.
The finite set $(C\setminus U)(K)$ has empty interior in the smooth
analytic curve $C(K)$.
\end{proof}

\subsection{Lifting the projective representation}
The sign at $t=\infty$ prevents $r_\ell$ itself from descending
to $\Pi_{F_\ell}$. For the modularity argument it suffices to lift
$R_\ell\circ s$ on $G_\Q$. We prescribe the determinant of this
lift to be the mod-$\ell$ cyclotomic character $\chil$, as it is
for the action on the $\ell$-torsion of an elliptic curve.

Write $P=\PGL_2(\F_\ell)$. A projective matrix has a well-defined
determinant modulo squares, denoted by $\delta([M])=[\det M]$.
To prescribe an actual determinant, form the group
\[
 H_\ell=\{(g,d)\in P\times\F_\ell^\times:\delta(g)=[d]\}.
\]
There is a central extension
\begin{equation}\label{eq:det-extension}
 1\longrightarrow\{\pm I\}\longrightarrow\GL_2(\F_\ell)
 \xrightarrow{\,M\mapsto([M],\det M)\,}H_\ell\longrightarrow 1.
\end{equation}
Indeed, a representative $M$ of $g$ can be multiplied by a scalar
whose square is $d/\det M$.

\begin{proposition}\label[proposition]{prop:brauer-lift}
Let $k$ be a number field and $(\bar\rho,d):G_k\to H_\ell$ a
continuous homomorphism. If this homomorphism lifts through
\eqref{eq:det-extension} over every completion of $k$, then it
lifts over $k$. Any two lifts differ by a quadratic character.
\end{proposition}

\begin{proof}
Pulling back \eqref{eq:det-extension} gives an obstruction class
$\alpha\in H^2(k,\mu_2)$. Indeed, a set-theoretic section of the
finite quotient in \eqref{eq:det-extension} gives a continuous
$2$-cocycle on $G_k$, and a continuous cochain trivializing it
gives a homomorphic lift. Kummer theory identifies
$H^2(k,\mu_2)$ with $\Br(k)[2]$. Each local lift
trivializes the restriction of $\alpha$ at the corresponding
place. The Brauer--Hasse--Noether theorem
\cite[Ch.~VII, Theorem~7.1]{MilneCFT} gives an injection
\[
                \Br(k)\hookrightarrow\prod_v\Br(k_v),
\]
so $\alpha=0$. Two lifts differ pointwise
by an element of the central kernel $\{\pm I\}$, hence by a
quadratic character.
\end{proof}

\begin{proposition}\label[proposition]{prop:elliptic-lift}
For every Selmer section $s$ of $F_\ell$ there is a continuous
representation $\rho_s:G_\Q\to\GL_2(\F_\ell)$ such that
\begin{equation}\label{eq:lift-properties}
 \mathbb P\rho_s=R_\ell\circ s,\qquad \det\rho_s=\chil.
\end{equation}
For every place $v$ and every $x_v\in F_\ell(\Q_v)$ inducing
$s_v$, there are points $u_v\in U_\ell(\Q_v)$ arbitrarily close
to $x_v$ for which
\begin{equation}\label{eq:local-elliptic-comparison}
 \rho_s|_{G_{\Q_v}}\simeq E_{u_v}[\ell]\otimes\varepsilon_v
\end{equation}
with $\varepsilon_v$ a possibly trivial quadratic character
of $G_{\Q_v}$.
\end{proposition}

\begin{proof}
The Weil pairing gives $\det r_\ell=\chil\circ q_{U_\ell}$.
Since $j_*$ is surjective, $\delta\circ R_\ell=[\chil]\circ q_{F_\ell}$.
Hence $(R_\ell\circ s,\chil)$ takes values in $H_\ell$.

Let $T$ be the $P$-torsor on $F_\ell$ defined by $R_\ell$.
A choice of geometric point in a fibre identifies its Galois
action with a homomorphism to $P$, well defined up to conjugacy.
Since $x_v$ induces $s_v$, the fibre $T_{x_v}$ represents
$(R_\ell\circ s)|_{G_{\Q_v}}$. By \cref{lem:local-constancy}
there are points $u_v\in U_\ell(\Q_v)$ arbitrarily close to $x_v$
with $T_{u_v}\simeq T_{x_v}$. On $U_\ell$ this class is the
projective action on $E_{u_v}[\ell]$.

Conjugating the action on $E_{u_v}[\ell]$ by a lift of the
projective change of basis gives the prescribed projectivization
without changing the determinant $\chil|_{G_{\Q_v}}$. This gives
local lifts at all places, including the real place. Now
\cref{prop:brauer-lift} gives \eqref{eq:lift-properties}, and
the ambiguity of the local lift gives
\eqref{eq:local-elliptic-comparison}.
\end{proof}

The point $u_v$ need only give the same projective representation
as $x_v$. Its section may be different. In particular, we are free
to use a different elliptic curve at each place in the calculations
that follow.

\newpage
\section{An invariant line}\label{sec:local}

Let $s$ be a Selmer section of $F_\ell$, with $\ell\geq5$ prime.
We shall prove that $(R_\ell\circ s)(G_\Q)$ fixes a point of
$\mathbb P^1(\F_\ell)$. The lift $\rho_s$ of
\cref{prop:elliptic-lift} is determined only up to a quadratic
twist. We use this freedom to arrange that its conductor away
from $\ell$ is exactly two.

\subsection{Local Frey curves}
At a finite prime $p$, choose $u_p=[x:y:z]$ as in
\eqref{eq:local-elliptic-comparison} and scale the coordinates so
that $x,y,z\in\Z_p$ and at least one is a unit. We normalize
$v_p(p)=1$. Set
\[
 A=x^\ell,\qquad B=y^\ell,\qquad D=-z^\ell.
\]
Since $A+B+D=0$, at least two of the three terms are units.
The Frey curve and its basic invariants are
\begin{equation}\label{eq:frey}
 \begin{split}
 E_{A,B}:\quad v^2&=w(w-A)(w+B),\\
 c_4&=16(A^2+AB+B^2),\qquad
 \Delta=16A^2B^2D^2 .
 \end{split}
\end{equation}
The Legendre parameter is $-B/A$. Substituting
$w=A\xi$ and $v=A^{3/2}\eta$ identifies the two curves over
$\Q_p(\sqrt A)$, with the change of square root acting by negation.
Hence they differ by a quadratic twist. We may also permute
$A,B,D$ and change all three signs at the cost of at most a
quadratic twist. Indeed, the translation $w=w'+A$ gives $E_{D,A}$,
and $w=-w'$ interchanges $A,B$ up to a twist by $-1$.
The same twist replaces $(A,B)$ by $(-A,-B)$.

For odd $p$ take $E_p=E_{A,B}$. If all three terms are units the
curve has good reduction. Otherwise $c_4$ is a unit, so the model
is minimal and has multiplicative reduction. In both cases
\begin{equation}\label{eq:odd-reduction}
             v_p(\Delta_{\min}(E_p))=2\ell\,v_p(xyz).
\end{equation}

At $p=2$ exactly one term is even. Permute the terms and, if
necessary, change all three signs so that $B$ is even and
$A\equiv-1\pmod4$. Write $E_2=E_{A,B}$ in this ordering.
Now $m=v_2(B)$ is a positive multiple of $\ell$, so $m\geq5$.
The substitution $w=4w'$ and $v=8v'+4w'$ gives
\[
 (v')^2+w'v'=(w')^3+\frac{B-A-1}{4}(w')^2-\frac{AB}{16}w' .
\]
This integral model has $c_4$ a unit and
\begin{equation}\label{eq:even-reduction}
 v_2(\Delta_{\min})=2m-8>0 .
\end{equation}
Thus $E_2$ also has multiplicative reduction, but here
$\ell\nmid v_2(\Delta_{\min})$ since $\ell\geq5$.

\subsection{Inertia and the Serre weight}
Write $I_p\subset G_{\Q_p}$ for the inertia group.
Consider a semistable elliptic curve $F/\Q_p$ with $p\ne\ell$.
If $F$ has good reduction, $F[\ell]$ is unramified. In the multiplicative case
an unramified quadratic twist gives a Tate curve $E_{q_F}$ with
parameter $q_F$. Write $\F_\ell(1)$ for the one-dimensional representation
with character $\chil$. The $\ell$-torsion of the Tate curve
fits into an exact sequence
\[
 0\longrightarrow\F_\ell(1)\longrightarrow E_{q_F}[\ell]
 \longrightarrow\F_\ell\longrightarrow0.
\]
Under the Tate uniformization the left term is given by roots
of unity and a lift of $1$ in the right term is represented by
$q_F^{1/\ell}$. The extension class is therefore the class of
$q_F$ in $\Q_p^\times/(\Q_p^\times)^\ell$. Every unit in
the maximal unramified extension has an $\ell$-th root there, and
the value group remains $\Z$. Since
$v_p(q_F)=v_p(\Delta_{\min})$, we obtain
\begin{equation}\label{eq:tate-unramified}
 F[\ell]\ \text{is unramified}
 \quad\Longleftrightarrow\quad \ell\mid v_p(\Delta_{\min}).
\end{equation}
In the ramified case inertia acts by a nontrivial group of
unipotent matrices, so its fixed subspace has dimension one.
Wild inertia is pro-$p$ and hence acts trivially. The conductor
exponent is therefore one.

\newpage
At $p=\ell$ we use Serre's calculation of the weight
\cite[\S\S2.8--2.9, Propositions~4--5]{Serre1987}.
For good reduction the weight is two. For multiplicative reduction
the weight is again two if $\ell\mid v_\ell(\Delta_{\min})$.
In this case the valuation of the Tate parameter is divisible by
$\ell$, so its Kummer class has a unit representative and the
representation is finite flat at $\ell$. By \eqref{eq:odd-reduction}
these two cases exhaust the possibilities for $E_\ell$.
Unramified quadratic twists do not change either the conductor
or the weight.

\subsection{A global quadratic twist}
By \eqref{eq:local-elliptic-comparison}, after absorbing the
quadratic twists from our changes of equation, we have
\[
  \rho_s|_{G_{\Q_p}}\simeq E_p[\ell]\otimes\alpha_p
\]
for a quadratic character $\alpha_p$ at each finite prime $p$.
It suffices to match these characters on inertia. We recall the
argument over $\Q$ for this step of Steklov's proof
\cite[Lemma~5.4]{Steklov}.

\begin{lemma}[Quadratic characters over $\Q$]
\label[lemma]{lem:quadratic-patching}
Let $S$ be a finite set of rational primes and let $\varepsilon_p$
be a quadratic character of $G_{\Q_p}$ for $p\in S$. There is a
global quadratic character $\psi:G_\Q\to\{\pm1\}$, unramified
at all finite primes outside $S$, such that
\[
 \psi|_{I_p}=\varepsilon_p|_{I_p}\qquad(p\in S).
\]
\end{lemma}
\begin{proof}
Enlarge $S$ to include $2$ if necessary, prescribing the trivial
character there in that case. Write local quadratic characters as
square classes by Kummer theory. At an odd prime the unramified
classes are exactly those of even valuation. Thus the product
$d_0$ of the odd primes in $S$ where $\varepsilon_p$ is ramified
has the required inertia at all odd primes.

The group $\Q_2^\times/\Q_2^{\times 2}$ has basis $-1,2,5$ over
$\F_2$, since the square class of an odd unit is determined
by its residue modulo $8$. The unramified classes form the
subgroup generated by $5$, as $X^2-X-1$ is irreducible and
separable modulo $2$. We can therefore multiply $d_0$ by one of
$1,-1,2,-2$ to obtain the required class at $2$ modulo this
subgroup. This leaves all odd inertia restrictions unchanged.
The resulting rational square class defines $\psi$.
\end{proof}

Let $S$ consist of $2$, $\ell$ and the finite primes at which
$\rho_s$ ramifies. This set is finite because the representation
cuts out a finite extension of $\Q$. If $p\notin S$, then
$E_p[\ell]$ is unramified by \eqref{eq:odd-reduction} and
\eqref{eq:tate-unramified}, so $\alpha_p$ is unramified as well.
Apply \cref{lem:quadratic-patching} to the $\alpha_p$ for $p\in S$
and put $\sigma_s=\rho_s\otimes\psi$. Then at every finite prime
\begin{equation}\label{eq:unramified-comparison}
  \sigma_s|_{G_{\Q_p}}\simeq E_p[\ell]\otimes\nu_p,\qquad
  \nu_p=\alpha_p\,\psi|_{G_{\Q_p}}\ \text{unramified}.
\end{equation}
Since $\psi^2=1$, we still have
$\det\sigma_s=\chil$ and $\mathbb P\sigma_s=R_\ell\circ s$.

\begin{proposition}\label[proposition]{prop:reducible}
The representation $\sigma_s$ is reducible over $\F_\ell$.
Consequently $(R_\ell\circ s)(G_\Q)$ fixes a line in $\F_\ell^2$.
\end{proposition}

\begin{proof}
Suppose $\sigma_s$ is irreducible over $\F_\ell$.
Since its determinant is $\chil$, complex conjugation has
eigenvalues $1$ and $-1$. Any invariant line over $\overline{\F}_\ell$
would have to be one of these two eigenspaces, both defined over
$\F_\ell$. Thus $\sigma_s$ is odd and absolutely irreducible.

We compute its Serre level and weight from
\eqref{eq:unramified-comparison}. At every odd $p\ne\ell$
the representation is unramified by \eqref{eq:odd-reduction}
and \eqref{eq:tate-unramified}. At $2$, the valuation $2m-8$
in \eqref{eq:even-reduction} gives nontrivial tame inertia
and conductor exponent one. The prime-to-$\ell$ Artin conductor
is therefore $2$. At $\ell$, the preceding calculation for
$E_\ell$ gives weight two.

By the strong form of Serre's modularity theorem, $\sigma_s$
would arise from a cuspidal eigenform of weight two and level
two. For the even conductor case used here, see
\cite[Theorems~1.2 and~9.1]{KhareWintenbergerI} and
\cite{KhareWintenbergerII,Kisin}. The character is necessarily
trivial, whereas $S_2(\Gamma_0(2))=0$ since $X_0(2)$ has genus
zero \cite[Ch.~6]{Stein}. This contradiction proves the first
assertion. The second follows from $\mathbb P\sigma_s=R_\ell\circ s$.
\end{proof}

\newpage
\section{A cover mapping to \texorpdfstring{$X_0(4\ell)$}{X0(4l)}}\label{sec:fixed}

For a prime $\ell\geq5$, a line in $E[\ell]$ gives a cyclic
subgroup of order $\ell$. Together with one point of order two
this would give level $2\ell$. For $\ell=5$ the curve $X_0(10)$
has genus zero, so \cref{cor:descent-criterion} would not apply.
Using two independent points of order two gives level $4\ell$
on an isogenous curve and treats all primes $\ell\geq5$ at once.

\begin{proposition}\label[proposition]{prop:fixed-line}
Every Selmer section $s$ of $F_\ell$ has a finite \'etale
neighbourhood $Y\to F_\ell$ admitting a nonconstant morphism
$Y\to X_0(4\ell)$ over $\Q$.
\end{proposition}

\begin{proof}
Choose a line $L\subset\F_\ell^2$ fixed by $(R_\ell\circ s)(G_\Q)$
as in \cref{prop:reducible}. Its stabilizer $B$ in
$\PGL_2(\F_\ell)$ satisfies
\[
               s(G_\Q)\subset R_\ell^{-1}(B)\subset\Pi_{F_\ell}.
\]
The middle group is open and hence defines a finite \'etale
neighbourhood $Y\to F_\ell$ of $s$. In particular this cover is
\'etale even at the boundary, since $R_\ell$ is defined on
$\Pi_{F_\ell}$.

Put $V=Y\times_{F_\ell}U_\ell$ and denote the pullback of $E$
to $V$ again by $E$. The action of $\Pi_V$ on $E[\ell]$ preserves
$L$, because its projective image lies in $B$. Thus $L$ defines
a cyclic subgroup scheme $K_\ell\subset E[\ell]$ over $V$.

Let $H_1,H_2\subset E[2]$ be generated by $(0,0)$ and $(1,0)$
in \eqref{eq:legendre-map}, respectively. Write
$\varphi_i:E\to E_i=E/H_i$ for the quotient isogenies. We claim
that the composite
\[
 E_1\xrightarrow{\,\widehat\varphi_1\,}E
    \xrightarrow{\,\varphi_2\,}E_2
\]
has cyclic kernel $K_4$ of order four. On each geometric fibre
the image of $E_1[2]$ under $\widehat\varphi_1$ is $H_1$, since
$\varphi_1\widehat\varphi_1=[2]$ and the image has order two.
As $H_1\cap H_2=0$, the elements of $K_4$ killed by $2$ are
precisely those in $\ker\widehat\varphi_1$. There are only two
such elements, proving the claim.

The subgroup $\varphi_1(K_\ell)$ has order $\ell$ because
$\deg\varphi_1=2$. Hence
\[
                    K_4+\varphi_1(K_\ell)\subset E_1
\]
is cyclic of order $4\ell$. This pair of an elliptic curve and
a cyclic subgroup defines a morphism $V\to X_0(4\ell)$ over $\Q$.
If the morphism were constant, $j(E_1)$ would be constant.
The modular polynomial for $2$-isogenies would then force $j(E)$
to be constant, contrary to \eqref{eq:legendre-map}. Since $Y$
is smooth and $X_0(4\ell)$ is proper, the morphism extends
uniquely to $Y$.
\end{proof}

\begin{corollary}\label[corollary]{cor:prime}
For every prime $\ell\geq5$, each Selmer section of $F_\ell$
is induced by a unique rational boundary point.
\end{corollary}

\begin{proof}
The index of $\Gamma_0(4\ell)$ is $6(\ell+1)$, the number of cusps
is six, and there are no elliptic points
\cite[Ch.~6]{Stein}. Hence
\[
 g(X_0(4\ell))=1+\frac{6(\ell+1)}{12}-\frac62
              =\frac{\ell-3}{2}>0 .
\]
By \cref{prop:fixed-line,cor:descent-criterion}, the section
comes from a rational point $x$ of $F_\ell$. Uniqueness follows
from the injectivity proved in \cref{sec:descent}.

We can see directly that $x$ lies on the boundary. If
$x\in U_\ell(\Q)$, the projective action on $E_x[\ell]$ is
conjugate to $R_\ell\circ s$, so $E_x[\ell]$ contains a
$G_\Q$-stable line. Applying the preceding construction to
$E_x$ over $\Q$ would give a rational cyclic isogeny of degree
$4\ell$. By the Mazur--Kenku classification
\cite[Theorem~2.1]{GonzalezNajman}, the only such degrees above
$19$ are $21,25,27,37,43,67,163$. None is divisible by four.
\end{proof}

\newpage
\section{Passage to arbitrary degrees}\label{sec:completion}

If $d\geq3$ divides $n$, put $m=n/d$. The power map
\begin{equation}\label{eq:powers}
 F_n\longrightarrow F_d,\qquad
 [X:Y:Z]\longmapsto [X^m:Y^m:Z^m]
\end{equation}
is finite. It ramifies at each boundary point when $m>1$.
For instance, at $[0:1:1]$ it pulls back $X/Z$ to $(X/Z)^m$.
For prime $d\geq5$, \cref{cor:prime} places the image section at
a boundary point, so we need \cref{prop:transfer} even at a branch point.

If $n\geq4$ has no prime divisor at least five, then $3\mid n$ or
$4\mid n$. For these degrees it suffices to exhibit maps to two
modular curves of genus one.

\begin{lemma}\label[lemma]{lem:low}
There is an isomorphism $F_3\simeq X_0(27)$ over $\Q$ and a
nonconstant morphism $F_4\to X_0(32)$ over $\Q$. Both modular
curves have genus one. Every rational point of $F_3$ or $F_4$
is on the boundary.
\end{lemma}

\begin{proof}
On $F_3$, write $a=X/Z$ and $b=Y/Z$. Then
\[
 x=\frac{12}{a+b},\qquad y=\frac{36(a-b)}{a+b}
 \quad\text{give}\quad y^2=x^3-432.
\]
The inverse is $a=(36+y)/(6x)$, $b=(36-y)/(6x)$. This
Weierstrass equation is a model of $X_0(27)$
\cite[\S10.1]{KrizLi}. The birational maps extend to isomorphisms
of smooth projective curves.

On $F_4$, take the quotient by the sign change of $Y$.
The functions $u=X/Z$ and $v=(Y/Z)^2$ satisfy $v^2=1-u^4$.
On this quotient put
\[
 x=\frac{2(1+v)}{u^2},\qquad y=\frac{4(1+v)}{u^3}.
\]
Then $y^2=x^3+4x$, which is the model of $X_0(32)$ in
\cite[Proposition~2.1]{Tian}. The inverse on the quotient is
$u=2x/y$, $v=2x^3/y^2-1$. In particular, the map from $F_4$
is nonconstant and extends over the entire curve.

We determine the points without invoking Fermat's Last Theorem.
For each elliptic curve the group of rational points equals its
compact finite abelian descent set \cite[\S5 and Corollary~8.8]{Stoll}.
Its image in any finite completion is a countable compact group,
hence finite by the Baire category theorem. The projection is
injective, so both groups are finite.

For the primes of good reduction indicated below, counting
points, including the point at infinity, gives
\[
 \begin{array}{c|ccc}
 &\F_3&\F_5&\F_7\\ \hline
 y^2=x^3-432 & \text{--}&6&9\\
 y^2=x^3+4x &4&8&\text{--}
 \end{array}
\]
At a prime $p$ of good reduction the kernel of reduction is
pro-$p$, so the prime-to-$p$ torsion injects. For the cubic the
prime-to-$5$ part of the group order divides $6$ and the
prime-to-$7$ part divides $9$. Thus the order divides $3$.
The second row gives the bound $4$ in the same way. The three
rational boundary points on $F_3$ exhaust the first group.
On the quotient of $F_4$ the four distinct points
$(u,v)=(0,\pm1),(\pm1,0)$ exhaust the second. None is the image
of a point with $XYZ\ne0$.
\end{proof}

\begin{proof}[Proof of \cref{thm:main}]
Let $s$ be a section of $F_n/\Q$. Since
$g(F_n)=(n-1)(n-2)/2\geq2$, the local section theorems
\cite[Theorem~1.1]{OpenAI} and \cite[Corollary~3.13]{Mochizuki}
show that $s$ is Selmer.

If a prime $\ell\geq5$ divides $n$, push $s$ forward along
\eqref{eq:powers} with $d=\ell$. The images of the local points
of $s$ show that this section of $F_\ell$ is Selmer. It is
geometric by \cref{cor:prime}, so \cref{prop:transfer} gives a
rational point of $F_n$ inducing $s$.

Otherwise choose $d\in\{3,4\}$ dividing $n$ and compose
\eqref{eq:powers} with the map in \cref{lem:low}. Apply
\cref{cor:descent-criterion} with $Y=F_n$ and the identity cover.
Again $s$ is geometric. The injectivity of $\kappa_{F_n}$ was
proved in \cref{sec:descent}.

By \cref{cor:prime,lem:low} every rational point of $F_d$ lies on
a coordinate axis. Its preimages lie on the same axis. Setting
each coordinate equal to zero in turn gives the list following
\cref{thm:main}.
\end{proof}

\begin{proof}[Proof of \cref{cor:dominant}]
Let $f:C\to F_n$ be the given morphism. By Riemann--Hurwitz,
$C$ has genus at least two, so every section $s$ of $C$ is
Selmer by the same local theorems. By \cref{thm:main} the section
$f_*s$ comes from a rational point of $F_n$. Apply
\cref{prop:transfer} to $f$ and use the injectivity of $\kappa_C$.
\end{proof}

\AddToHook{cmd/thebibliography/after}{\setlength{\itemsep}{0.45em}\raggedright}
\bibliographystyle{plain}
\bibliography{fermat-sections}

\end{document}